\documentclass[11pt,reqno]{amsart}
\usepackage[a4paper,margin=25mm]{geometry}
\usepackage[T1]{fontenc}
\usepackage{lmodern,microtype,amssymb,mathtools}
\usepackage[colorlinks=true,linkcolor=blue,citecolor=blue,urlcolor=blue]{hyperref}
\DeclareMicrotypeSet[expansion]{latintext}{encoding=T1}
\UseMicrotypeSet[expansion]{latintext}
\newtheorem{theorem}{Theorem}[section]
\newtheorem{lemma}[theorem]{Lemma}
\newtheorem{proposition}[theorem]{Proposition}
\newtheorem{corollary}[theorem]{Corollary}
\theoremstyle{remark}
\newtheorem{remark}[theorem]{Remark}
\numberwithin{equation}{section}
\newcommand{\R}{\mathbb R}
\newcommand{\Q}{\mathbb Q}
\newcommand{\Z}{\mathbb Z}
\newcommand{\N}{\mathbb N}
\hypersetup{pdftitle={The Deng--Chen conjecture on the line: spectrality and the open set condition},
            pdfauthor={Jinjun Li}}
\title[The Deng--Chen conjecture on the line]{Homogeneous spectral self-similar measures on the line
	satisfy the open set condition}
\author{Jinjun Li}
\address{School of Mathematics and Information Science, Guangzhou University, Guangzhou, P. R. China}
\email{lijinjun@gzhu.edu.cn}
\begin{document}

\begin{abstract}
We resolve the Deng--Chen conjecture in dimension one.
Let $a\in\R$ with $|a|>1$ and let $D\subset\R$ be finite with at
least two elements. If the self-similar measure generated by
$x\mapsto a^{-1}(x+d)$, $d\in D$, with positive weights is spectral,
then the weights are equal and the associated iterated function
system satisfies the open set condition. In fact, $a$ is an integer
and all digit differences lie in a common lattice.
\end{abstract}
\maketitle

\section{Introduction}

The existence of an orthonormal basis of exponentials for a measure
reveals a connection between Fourier analysis and the geometry of
its support. For Lebesgue measure restricted to a set of finite
positive measure, this connection is at the heart of Fuglede's
spectral set problem \cite{Fuglede}. The discovery by Jorgensen and
Pedersen \cite{JP} that the middle-fourth Cantor measure admits an
exponential orthonormal basis, while the middle-third Cantor measure
does not, brought this problem into the setting of fractal measures.
Both measures arise from two-map self-similar systems with separated
pieces, yet their Fourier behavior is fundamentally different.
Compatible pairs and Hadamard triples give powerful sufficient
conditions for spectrality \cite{LW,DHL}. In the converse direction,
what restrictions does the existence of a Fourier basis impose on
the associated iterated function system (IFS)?

Let $A$ be a real $r\times r$ matrix with all eigenvalues of modulus
greater than one, and let $D\subset\R^r$ consist of $m\ge2$ distinct
digits. For $p_d>0$ with $\sum_{d\in D}p_d=1$, the IFS given by
$\phi_d(x)=A^{-1}(x+d)$, $d\in D$, has a unique compact
attractor $T$ and a unique invariant probability measure $\mu$ satisfying
\begin{equation}\label{invariant}
 T=\bigcup_{d\in D}\phi_d(T),\qquad
 \mu=\sum_{d\in D}p_d(\phi_d)_*\mu .
\end{equation}
See \cite{Hutchinson} for the self-similar case. For a measurable
map $L:X\to Y$ and a measure $\mu$ on $X$, the \emph{pushforward}
$L_*\mu$ is the measure on $Y$ defined by
$(L_*\mu)(E)=\mu(L^{-1}(E))$ for every measurable set $E\subseteq Y$.
In \eqref{invariant}, we take $L=\phi_d$ for each $d\in D$.

We call $\mu$
\emph{spectral} if there exists a countable set $\Lambda\subset\R^r$
such that
$
 \big\{ e^{2\pi\mathrm i\langle\lambda,x\rangle}:
                  \lambda\in\Lambda\big\}
$
is an orthonormal basis of $L^2(\mu)$. Such a set $\Lambda$ is called
a \emph{spectrum} of $\mu$. The IFS satisfies the \emph{open set condition} (OSC)
if there exists a nonempty open set $O\subset\R^r$ such that
\[
\bigcup_{d\in D}\phi_d(O)\subseteq O
\quad\text{and}\quad
\phi_d(O)\cap\phi_{d'}(O)=\varnothing
\quad(d\ne d').
\]

Motivated by the conjecture of \L aba and Wang
\cite[Conjecture~3.1]{LW} on spectral self-similar measures on the
line, Deng and Chen isolated the issues of weight uniformity and
geometric separation and extended the problem to general self-affine
systems. This led to the following conjecture.

\smallskip
\noindent\textbf{Deng--Chen conjecture} \cite[Conjecture~2]{DC}.
\emph{If $\mu$ in \eqref{invariant} is spectral, then $p_d=1/m$
for every $d\in D$ and the associated IFS satisfies the OSC.}\par
\smallskip

Dutkay and Lai \cite{DL} had established the weight assertion under
measure non-overlap. Deng and Chen \cite[Theorem~1.1]{DC} removed that
hypothesis in every dimension and obtained a weaker form of measure
non-overlap on an invariant Borel set of full measure. In particular,
the digits generating a random point can be recovered almost surely.
They also deduced the OSC under the weak separation condition,
in particular for integral systems
\cite[Corollaries~3.2--3.3]{DC}. Thus the weight assertion is known
in full generality, and the remaining question is whether spectrality
alone forces the OSC. The difficulty is to pass from almost sure
separation in measure to uniform geometric separation across scales.

In this paper we settle the Deng--Chen conjecture in dimension one
for arbitrary finite real digit sets and any real expansion
factor $a$ with $|a|>1$. In fact, we obtain a stronger arithmetic rigidity result.

\begin{theorem}\label{main}
Let $a\in\R$ with $|a|>1$ and let $D\subset\R$ consist of $m\ge2$
distinct digits. Suppose that the self-similar probability measure
generated by the maps
\[
              \phi_d(x)=a^{-1}(x+d),\qquad d\in D,
\]
with positive weights $p_d$ is spectral. Then
\begin{enumerate}
\item $p_d=1/m$ for every $d\in D$.
\item $a\in\Z$ and $D\subset d_0+c\Z$ for some $d_0\in D$ and $c>0$.
\item The associated IFS satisfies the open set condition.
\end{enumerate}
In particular, this IFS is affinely conjugate to one with an
integer expansion and integer digits.
\end{theorem}

Here \emph{affinely conjugate} means that a single invertible
affine change of coordinates transforms every map of the original
IFS into the corresponding map of the new IFS. For $d_0$ and $c$
as in (2), let $x_0=d_0/(a-1)$ be the fixed point of $\phi_{d_0}$.
Then
\begin{equation}\label{affine-map}
 L(x)=\frac{x-x_0}{c},\qquad
 (L\circ\phi_d\circ L^{-1})(y)
   =a^{-1}\left(y+\frac{d-d_0}{c}\right),\qquad d\in D.
\end{equation}
Thus the expansion remains $a$ and the new digit set is
$(D-d_0)/c\subset\Z$.

\smallskip
\noindent\textbf{From integer to real digits.}\enspace
Lu \cite[Theorem~1.1]{Lu} recently proved that for $a>1$ and
a finite set of at least two integer digits, spectrality of the
equal-weight measure forces $a\in\N$. Since the affine conjugacy
above preserves both spectrality and the OSC, this result together
with \cite[Theorem~1.1 and Corollary~3.3]{DC} settles the
Deng--Chen conjecture for $a>1$ whenever the digit differences are
\emph{commensurate}, that is, $D-D=\{d-d':d,d'\in D\}\subset c\Z$
for some $c>0$.

For integer digits and $a>1$, Lu first deduces $a^r\in\Q$ for
some $r\in\N$ from the existence of an infinite orthogonal family
of exponentials \cite[Theorem~1.2]{Lu}. The new difficulty for
arbitrary real digits is to derive the arithmetic structure of $D$
from spectrality. Indeed, we can always normalize two distinct
digits $d_0,d_1$ to $0,1$. A common scale $c$ exists precisely
when all the ratios $(d-d_0)/(d_1-d_0)$, $d\in D$, are rational.
No affine change of coordinates can alter these ratios.

Our approach uses completeness to recover the common scale and
the rationality of $a$ simultaneously. More precisely,
Proposition~\ref{exact} produces a \emph{single} nonzero frequency
$\lambda$ whose phases agree exactly across all digits at the
first two positions:
\[
       a^{-1}\lambda(D-D)\subset\Z,\qquad
       a^{-2}\lambda(D-D)\subset\Z .
\]
The first inclusion gives the common scale $c=|a/\lambda|$.
For any fixed $d\ne d'$, the ratio of the two corresponding
integers is $a$. We thus obtain commensurability and $a\in\Q$
in the same step. Rationality also allows us to treat $a<-1$
by grouping consecutive digits in pairs and clearing denominators.

Together with the absence of exact overlaps, the arithmetic
rigidity in (2) yields the OSC. The theorem applies to both
singular and absolutely continuous measures. For absolutely
continuous spectral measures with $a>1$, Dutkay and Lai
\cite[Theorem~1.6]{DL} had already shown that the weights are equal,
$a=m$, and the digit set can be normalized to integers.
Our proof does not require a classification of the spectral digit sets.
In the terminology of
\L aba and Wang \cite[Conjecture~3.1]{LW}, Theorem~\ref{main} gives
(a), (b) and the reduction to integer digits in (c). The additional
complementing-set assertion in (c) fails in general \cite{AHL}.

\smallskip
\noindent\textbf{Related work.}\enspace
For $D=\{d_0,d_1\}$, every digit difference is an integer multiple
of $|d_1-d_0|$. With equal weights and $a>1$, normalizing the digits
to $0$ and $1$ gives a Bernoulli convolution with contraction ratio
$1/a$. Hu and Lau \cite{HL} studied when such a measure admits
infinitely many mutually orthogonal exponentials. Dai \cite{Dai}
proved that it admits a Fourier basis precisely when $a$ is an even
integer. Consecutive-digit models likewise have a prescribed
scale~\cite{DHLai,DHLau,Deng}.

The question of whether spectrality forces commensurability first
arises with three real digits. In this case, Cao \cite{Cao} proved
that spectrality of the equal-weight measure implies $a\in3\Z$
and $D-D\subset c\Z$ for some $c>0$. For four real digits and
$a>1$, An, He and Lai \cite{AHL} established commensurability
as part of their classification of spectral self-similar measures.

A route beyond these special digit configurations uses arithmetic
information about the zeros of the one-digit mask
\[
 M_D(\xi)=\frac1m\sum_{d\in D}e^{-2\pi\mathrm i d\xi}.
\]
For general real digits and $a>1$, An and Wang \cite{AW}
(see also \cite[Theorem~1.3]{AHL}) proved that spectrality forces
$a\in\N$ when the real zeros lie in a discrete additive subgroup
of $\R$. The issue for arbitrary real digits is therefore to
recover the common scale from completeness, without assuming
such structure for the mask zeros.

This search for rigidity also includes obstructions to spectrality
or Fourier frames, obtained from zero sets \cite{LZ} and entropy
\cite{WT}. For strongly separated spectral Hadamard--Moran systems,
Cheng, Li and Wu \cite{CLW} characterized the level-dependent
weights admitting Fourier frames and showed that spectrality
forces uniform weights at every level. In the present paper,
the common arithmetic scale supplies the missing link from
spectral completeness to geometric separation.

\smallskip
\noindent\textbf{Outline of the proof.}\enspace
For integer digits, $M_D$ is a Laurent polynomial in
$e^{-2\pi\mathrm i\xi}$ and has only finitely many zeros modulo one.
For arbitrary real digits it need not even be periodic.
The proof of Proposition~\ref{exact} in Section~\ref{sec:agreement}
requires no lower bound on the distance between distinct zeros.

Almost sure decoding identifies $L^2(\mu)$ with the $L^2$ space
of the product measure on digit sequences. By independence, the
inner product of two basis exponentials factors into one-digit
inner products. With $0\in\Lambda$, each basis exponential
$E_\lambda$ for $\lambda\ne0$ is orthogonal to the constant,
so $M_D(a^{-s}\lambda)=0$ at \emph{some} position $s$.

To locate this zero, let $H_j$ be the centered, normalized digit
at position $j$. By Parseval's identity,
$\mathbb P_j(\{\lambda\})=|\langle H_j,E_\lambda\rangle|^2$
defines a probability distribution on $\Lambda$. If this mass
is positive, the only vanishing mask factor occurs at $s=j$,
since a zero at any other position would make the coefficient
vanish.

The advantage of using a centered digit is that its one-digit
Fourier coefficient at a zero of $M_D$ is proportional to $M_D'$.
By Taylor's formula, when two distinct zeros are close, this
derivative is small at both. Combining this estimate with
completeness at earlier positions, we obtain for every fixed
finite set of positions $J\subset\N$
\[
 \mathbb P_j\big(\{\lambda\in\Lambda:
       a^{-s}\lambda(d-d')\in\Z\text{ for all }s\in J,\ d,d'\in D\}\big)
                    \longrightarrow 1\qquad(j\to\infty).
\]
Since $\mathbb P_j(\{0\})=0$, taking $J=\{1,2\}$ gives a single
nonzero frequency satisfying both inclusions above exactly.
Approximate agreement would yield neither a common scale for the
digit differences nor the rationality of $a$.

Section~\ref{sec:arithmetic} completes the proof of Theorem~\ref{main}.
After normalization, Lu's theorem gives $a\in\N$ for $a>1$.
For $a<-1$, we pair consecutive digits and clear denominators.
Applying Lu's theorem to the resulting IFS gives $a^2\in\N$,
hence $a\in\Z$ by rationality. We also give a direct proof for
both signs of $a$ by adapting Lu's finite-prefix argument
\cite[Section~4.2]{Lu}. By exact phase agreement,
a fixed lattice carries $\mathbb P_j$-mass tending to one.
If $|a|=P/Q$ in lowest terms with $Q>1$, divisibility forces
the relevant frequencies to grow rapidly. Logarithmic Fourier
decay \cite{GM} and Bessel's inequality on finite digit prefixes
then force the mass of this lattice to tend to zero, a contradiction.

Finally, the arithmetic rigidity gives uniform separation across
scales. For a \emph{word} $I=(d_1,\ldots,d_n)\in D^n$, write
\[
 \phi_I(x)=\phi_{d_1}\circ\cdots\circ\phi_{d_n}(x)
           =a^{-n}(x+\alpha_I),\qquad
 \alpha_I=\sum_{s=1}^n a^{n-s}d_s,
\]
where $\alpha_I$ is the normalized translation. Set
\[
 \Delta_n=\min_{I,J\in D^n,\ I\ne J}|\alpha_I-\alpha_J|.
\]
Almost sure decoding gives $\Delta_n>0$ at each level, whereas the
OSC is equivalent to a positive lower bound independent of $n$
\cite[Proposition~3.1]{DC}. This distinction matters: for $a=2$
and $D=\{0,1,\sqrt2\}$, writing $\alpha_I=u+\sqrt2\,v$ uniquely
determines nonnegative integers $u,v$ whose binary digits recover
$I$. Thus the $3^n$ translations are distinct and lie in
$[0,\sqrt2(2^n-1)]$, giving
\[
 0<\Delta_n\le\frac{\sqrt2(2^n-1)}{3^n-1}\longrightarrow0.
\]
For a spectral measure, however, $a\in\Z$ and $D-D\subset c\Z$
place every difference $\alpha_I-\alpha_J$ in the same lattice
$c\Z$. The absence of exact overlaps now yields $\Delta_n\ge c$
for every $n$, and hence the OSC.

\section{Spectral completeness and exact phase agreement}
\label{sec:agreement}

Assume the hypotheses of Theorem~\ref{main}. We use two probability
spaces, one for digit sequences and the other for frequencies.

\subsection{Almost sure decoding on the digit space}
\label{sec:decoding}
Deng and Chen \cite[Theorem~1.1]{DC} give $p_d=1/m$ for all $d\in D$
and a Borel set $T_\infty\subset T$ such that
\[
 \mu(T_\infty)=1,\qquad
 T_\infty=\bigcup_{d\in D}\phi_d(T_\infty),\qquad
 \mu\big(\phi_d(T_\infty)\cap\phi_{d'}(T_\infty)\big)=0
                 \quad(d\ne d').
\]
Let $\N=\{1,2,\ldots\}$ and $\Omega=D^{\N}$. Each $\omega\in\Omega$
is an infinite sequence of digits
\[
 \omega=(\omega_s)_{s\ge1}=(\omega_1,\omega_2,\ldots),
 \qquad \omega_s\in D .
\]
The word $(\omega_1,\ldots,\omega_n)$ is the \emph{prefix of length
$n$} of $\omega$. The \emph{cylinder set} associated with $I\in D^n$
is $[I]=\{\omega\in\Omega:(\omega_1,\ldots,\omega_n)=I\}$.

Let $\nu_D=\frac1m\sum_{d\in D}\delta_d$, where $\delta_d$ is unit
point mass at $d$. Equip $\Omega$ with the $\sigma$-algebra
$\mathcal F$ generated by the cylinders and the product measure
$\mathbb P=\nu_D^{\otimes\N}$. The coordinate random variables
$\omega\mapsto\omega_s$, $s\in\N$, are independent under $\mathbb P$
and each is uniformly distributed on $D$. In particular,
\[
 \mathbb P\big(\{\omega\in\Omega:\omega_s=d\}\big)=\frac1m
 \quad(d\in D),\qquad
 \mathbb P([I])=m^{-n}\quad(I\in D^n).
\]
For integrable $F$ write
$\mathbb E[F]=\int_\Omega F\,d\mathbb P$. Set
\[
 \Pi(\omega)=\sum_{s=1}^\infty a^{-s}\omega_s,\qquad
 \mathcal H=L^2(\Omega,\mathcal F,\mathbb P).
\]
The series converges uniformly. The left shift
$\theta(\omega_1,\omega_2,\ldots)=(\omega_2,\omega_3,\ldots)$
preserves $\mathbb P$, and
$\Pi(\omega)=\phi_{\omega_1}(\Pi(\theta\omega))$.
Since $\omega_1$ is uniform on $D$ and independent of $\theta\omega$,
the law of $\Pi$ satisfies the measure equation in \eqref{invariant}
with $p_d=1/m$. By uniqueness of the invariant probability measure,
$\Pi$ has law $\mu$. Hence each $\Pi(\theta^n\omega)$ also has law
$\mu$. On a single event of probability one, for every $n\ge0$,
the point $\Pi(\theta^n\omega)$ lies in $T_\infty$ and in exactly
one of the sets $\phi_d(T_\infty)$.

On this event, $\Pi(\theta\omega)\in T_\infty$, so
$x=\Pi(\omega)$ belongs to $\phi_{\omega_1}(T_\infty)$.
This determines $\omega_1$ from $x$.
Iterating with $ax-\omega_1=\Pi(\theta\omega)$ recovers all digits.
These tests are Borel measurable, so, assigning an arbitrary digit
when a test fails, we obtain a Borel map $R:\R\to\Omega$ with
$R\circ\Pi=\mathrm{id}$ almost surely. Thus $R_*\mu=\mathbb P$,
and the isometry $f\mapsto f\circ\Pi$ from $L^2(\mu)$ into
$\mathcal H$ is onto,
with inverse $F\mapsto F\circ R$.

Now let $I,J\in D^n$ be distinct words. On $[I]$ we have
$\Pi(\omega)=\phi_I(\Pi(\theta^n\omega))$. By independence of the
tail, the conditional law of $\Pi$ given $[I]$ is $(\phi_I)_*\mu$.
Since $R\circ\Pi=\mathrm{id}$ almost surely, $(\phi_I)_*\mu$ is
concentrated on $R^{-1}([I])$ and $(\phi_J)_*\mu$ on $R^{-1}([J])$.
These sets are disjoint, so the two conditional laws are mutually
singular. In particular, $\phi_I\ne\phi_J$.

\subsection{The Fourier basis on the digit space}
Translating a spectrum multiplies its exponentials by a common
factor of modulus one. We may therefore assume $0\in\Lambda$.
The functions
\[
 E_\lambda(\omega)=e^{2\pi\mathrm i\lambda\Pi(\omega)}
    =\prod_{s=1}^{\infty}v_{\lambda,s}(\omega_s),\qquad
 v_{\lambda,s}(d)=e^{2\pi\mathrm i a^{-s}\lambda d},
 \qquad \lambda\in\Lambda,
\]
form an orthonormal basis of $\mathcal H$. Here
$v_{\lambda,s}\in L^2(D,\nu_D)$, where the inner product is
\[
 \langle f,g\rangle_{\nu_D}
       =\frac1m\sum_{d\in D}f(d)\overline{g(d)}.
\]
We write $\langle F,G\rangle=\mathbb E[F\overline G]$ on
$\mathcal H$ and use $1$ for the constant function on either space.

With $\widehat\mu(\xi)=\int_{\R}e^{-2\pi\mathrm i\xi x}\,d\mu(x)$,
the mask in the introduction is $M_D=\widehat{\nu_D}$.
Independence gives
\begin{equation}\label{product}
 \langle E_\gamma,E_\lambda\rangle
   =\widehat\mu(\lambda-\gamma)
   =\prod_{s=1}^{\infty}M_D\big(a^{-s}(\lambda-\gamma)\big).
\end{equation}
For fixed $\xi$, the series $\sum_s |1-M_D(a^{-s}\xi)|$ converges
because $M_D(0)=1$ and the derivative $M_D'$ of the mask function
is bounded on $\R$. Thus the product in \eqref{product} vanishes if and only if
at least one of its factors vanishes. Indeed, writing
$z_s=M_D(a^{-s}(\lambda-\gamma))$, we may choose $N$ so large
that $\sum_{s=N}^\infty |1-z_s|<1/2$. Since $|z_s|\le1$,
a telescoping argument gives
\[
\left|1-\prod_{s=N}^n z_s\right|
\le \sum_{s=N}^n |1-z_s|<\frac12
\qquad(n\ge N).
\]
Hence the tail product is nonzero, and the entire product can
vanish only if one of the first $N-1$ factors vanishes.
The same argument applies if we omit finitely many factors.

To separate the $s$th digit from the others, write
\[
 E_\lambda^{(s)}(\omega)
   =\exp\!\left(2\pi\mathrm i\lambda
            \sum_{t\ne s}a^{-t}\omega_t\right),
 \qquad E_\lambda=v_{\lambda,s}(\omega_s)E_\lambda^{(s)} .
\]
For any $G\in\mathcal H$ depending only on the coordinates other
than $s$, we have
\begin{equation}\label{trace}
   \sum_{\lambda\in\Lambda}
     |\langle G,E_\lambda^{(s)}\rangle|^2=m\|G\|_2^2 .
\end{equation}
Indeed, fix $d_*\in D$ and apply Parseval to
$\sqrt m\,\mathbf 1_{\{\omega_s=d_*\}}G$. Its norm is $\|G\|_2$,
and its coefficient at $\lambda$ is
$m^{-1/2}\overline{v_{\lambda,s}(d_*)}
\langle G,E_\lambda^{(s)}\rangle$. Taking squares gives
\eqref{trace}.

\subsection{Localizing orthogonality by a single digit}
To locate the zero in \eqref{product}, we test the basis against
a single centered digit. Its linear dependence on the digit will
bring the derivative of $M_D$ into the argument.
Let
\[
 \bar d=\frac1m\sum_{d\in D}d,\qquad
 \sigma^2=\frac1m\sum_{d\in D}(d-\bar d)^2>0,\qquad
 h(d)=\frac{d-\bar d}{\sigma},\qquad H_j(\omega)=h(\omega_j).
\]
Then $\mathbb E[H_j]=0$ and $\|H_j\|_2=1$. The Fourier transform
of the signed measure $h\,\nu_D$ is
\[
 B(\xi)=\frac1m\sum_{d\in D}h(d)e^{-2\pi\mathrm i d\xi}
       =-\frac{M_D'(\xi)}{2\pi\mathrm i\sigma}
        -\frac{\bar d}{\sigma}M_D(\xi).
\]
If $u\ne v$ are real zeros of $M_D$, Taylor's formula with integral
remainder gives $|M_D'(u)|\le \tfrac12\|M_D''\|_\infty|u-v|$.
Interchanging $u$ and $v$ gives
\begin{equation}\label{near}
          |B(u)|+|B(v)|\le C_D|u-v|.
\end{equation}

For each $j\ge1$, define a measure $\mathbb P_j$ on the spectrum
$\Lambda$ by
\begin{equation}\label{spectral-law}
 \mathbb P_j(A)=\sum_{\lambda\in A}|\langle H_j,E_\lambda\rangle|^2,
             \qquad A\subseteq\Lambda .
\end{equation}
By Parseval's identity, $\mathbb P_j(\Lambda)=\|H_j\|_2^2=1$.
Thus, for each fixed $j$, we obtain the second probability space
mentioned at the beginning of Section~\ref{sec:agreement}, namely
$
 (\Lambda,2^\Lambda,\mathbb P_j),
$
where $2^\Lambda$ denotes the collection of all subsets of $\Lambda$.
On the first probability space $(\Omega,\mathcal F,\mathbb P)$,
the random element is the digit sequence $\omega$. On the second,
it is the frequency $\lambda$. The inner products in
\eqref{spectral-law} are computed with respect to $\mathbb P$.

Let $S_j=\{\lambda\in\Lambda:\mathbb P_j(\{\lambda\})>0\}$. Since
$H_j$ is centered, $0\notin S_j$. By independence,
\[
 \langle H_j,E_\lambda\rangle
    =B(a^{-j}\lambda)\langle 1,E_\lambda^{(j)}\rangle .
\]
For $\lambda\in S_j$ all the mask factors off $j$ are therefore
nonzero. Since $E_\lambda$ is orthogonal to $E_0=1$, we obtain
\begin{equation}\label{only}
 M_D(a^{-j}\lambda)=0,\qquad
 M_D(a^{-t}\lambda)\ne0\quad(t\ne j).
\end{equation}
In particular the sets $S_j$ are pairwise disjoint.

The next lemma shows that the coefficients of $H_jF$ on $S_j$
are asymptotically determined by the mean of $F$.

\begin{lemma}\label{concentration}
For each fixed $F\in\mathcal H$,
\begin{equation}\label{concl}
 \sum_{\lambda\in S_j}
   \big|\langle H_j(F-\mathbb E[F]),E_\lambda\rangle\big|^2
                         \longrightarrow0\qquad(j\to\infty).
\end{equation}
In particular, if $\mathbb E[F]\ne0$, then
\[
 \mathbb P_j\big(\{\lambda\in\Lambda:
                   \langle H_jF,E_\lambda\rangle=0\}\big)
                       \longrightarrow0 .
\]
\end{lemma}
\begin{proof}
First take $F=E_\gamma$ for a fixed $\gamma\in\Lambda\setminus\{0\}$.
Its mean is zero, and the disjointness of the $S_j$ gives
$\gamma\notin S_j$ for all sufficiently large $j$. For such $j$
and $\lambda\in S_j$,
\[
 \langle H_jE_\gamma,E_\lambda\rangle
    = B\big(a^{-j}(\lambda-\gamma)\big)
                   \langle E_\gamma^{(j)},E_\lambda^{(j)}\rangle .
\]
If the last factor is nonzero, orthogonality in \eqref{product}
forces $a^{-j}(\lambda-\gamma)$ to be a zero of $M_D$.
By \eqref{only}, $a^{-j}\lambda$ is another zero. They are distinct
because $\gamma\ne0$, and their distance is $|a|^{-j}|\gamma|$.
Applying \eqref{near} and then \eqref{trace} gives
\[
 \sum_{\lambda\in S_j}|\langle H_jE_\gamma,E_\lambda\rangle|^2
 \le C_D^2 |a|^{-2j}|\gamma|^2
      \sum_{\lambda\in\Lambda}
          |\langle E_\gamma^{(j)},E_\lambda^{(j)}\rangle|^2
 =m C_D^2|a|^{-2j}|\gamma|^2 .
\]

The nonconstant basis functions span a dense subspace of the
mean-zero functions. For $G\in\mathcal H$, Bessel's inequality gives
$
 \sum_{\lambda\in S_j}|\langle H_jG,E_\lambda\rangle|^2
            \le\|h\|_\infty^2\|G\|_2^2 .
$
Given $\varepsilon>0$, approximate $F-\mathbb E[F]$ in $L^2$ to
within $\varepsilon$ by a fixed finite linear combination of the
$E_\gamma$ with $\gamma\ne0$. By the triangle inequality in
$\ell^2(S_j)$, the limsup of the square root of the sum in
\eqref{concl} is at most $\|h\|_\infty\varepsilon$. This proves
\eqref{concl}.
For $\lambda\in S_j$ in the event of the last assertion, the
summand in \eqref{concl} equals
$|\mathbb E[F]|^2\mathbb P_j(\{\lambda\})$. Summing over these
frequencies proves the claim because $\mathbb P_j$ is supported
on $S_j$.
\end{proof}

\subsection{Exact phase agreement at fixed positions}
We compare a random frequency with finitely many fixed frequencies
whose orthogonality to the constant occurs at a prescribed position.

\begin{proposition}\label{exact}
For every finite $J\subset\N$,
\[
 \mathbb P_j\big(\{\lambda\in\Lambda:
        a^{-s}\lambda(d-d')\in\Z
        \text{ for all }s\in J,\ d,d'\in D\}\big)
                      \longrightarrow 1\qquad(j\to\infty).
\]
\end{proposition}
\begin{proof}
Fix $s\in J$. Consider the frequencies for which the only zero
in the product for $\langle 1,E_\gamma\rangle$ occurs at $s$,
\[
 \Gamma_s=\{\gamma\in\Lambda:
       M_D(a^{-s}\gamma)=0,\quad
                         \langle 1,E_\gamma^{(s)}\rangle\ne0\}.
\]
We first show that $v_{\gamma,s}$, $\gamma\in\Gamma_s$, span the
orthogonal complement of $1$ in $L^2(D,\nu_D)$. Each of these
vectors has mean zero. Suppose that $g$ has mean zero and is
orthogonal to all of them. For every $\gamma\in\Lambda$,
\[
 \langle g(\omega_s),E_\gamma\rangle
     =\langle g,v_{\gamma,s}\rangle_{\nu_D}
                              \langle 1,E_\gamma^{(s)}\rangle .
\]
This is zero at $\gamma=0$. If $\gamma\ne0$ and the second factor
is nonzero, orthogonality to $1$ gives $\gamma\in\Gamma_s$, so the
first factor vanishes. Completeness now gives $g=0$, as claimed.
Fix $m-1$ such frequencies, independent of $j$, whose vectors
form a basis of this subspace.

For one of these $\gamma$, set $F=E_\gamma^{(s)}$. Then
$\mathbb E[F]=\overline{\langle 1,E_\gamma^{(s)}\rangle}\ne0$.
For $j\ne s$, independence gives
\[
 \langle H_jF,E_\lambda\rangle
   = M_D(a^{-s}\lambda)\,B\big(a^{-j}(\lambda-\gamma)\big)
     \prod_{t\notin\{s,j\}}M_D\big(a^{-t}(\lambda-\gamma)\big).
\]
By Lemma~\ref{concentration} the $\mathbb P_j$-probability that this coefficient
vanishes tends to zero. Hence, with probability tending to one,
no zero in the product for $\langle E_\gamma,E_\lambda\rangle$
occurs outside $\{s,j\}$.

It remains to exclude a zero at $j$. If $\lambda\in S_j$ and
$M_D(a^{-j}(\lambda-\gamma))=0$, then \eqref{near}, now applied
at the other zero $a^{-j}\lambda$, gives
$|B(a^{-j}\lambda)|\le C_D |a|^{-j}|\gamma|$. Consequently
\[
 \begin{aligned}
 \mathbb P_j\big(\{\lambda\in\Lambda:
                   M_D(a^{-j}(\lambda-\gamma))=0\}\big)\le C_D^2|a|^{-2j}|\gamma|^2
      \sum_{\lambda\in\Lambda}|\langle 1,E_\lambda^{(j)}\rangle|^2
       =m C_D^2|a|^{-2j}|\gamma|^2\longrightarrow0 .
 \end{aligned}
\]
For $\lambda\in S_j$ and $j\ne s$ we have $\lambda\ne\gamma$ by
\eqref{only}. Hence a zero must occur. With probability tending
to one its only possible position is $s$, giving
$\langle v_{\gamma,s},v_{\lambda,s}\rangle_{\nu_D}=0$.

There are only $|J|(m-1)$ comparisons. The union bound shows that
all these orthogonalities hold simultaneously with probability
tending to one. Then $v_{\lambda,s}$ is orthogonal to the whole
mean-zero subspace and hence constant on $D$ for every $s\in J$.
The equality
$e^{2\pi\mathrm i a^{-s}\lambda d}=e^{2\pi\mathrm i a^{-s}\lambda d'}$
is precisely $a^{-s}\lambda(d-d')\in\Z$.
\end{proof}

\section{Arithmetic rigidity and the open set condition}
\label{sec:arithmetic}

Exact agreement at the first two positions for the \emph{same}
frequency gives a common scale for the digits and forces $a\in\Q$.

\begin{corollary}\label{commensurate}
Under the hypotheses of Theorem~\ref{main}, $a\in\Q$ and
$D\subset d_0+c\Z$ for some $d_0\in D$ and $c>0$.
\end{corollary}
\begin{proof}
Take $J=\{1,2\}$. For all sufficiently large $j$, the event in
Proposition~\ref{exact} has positive probability. Choose
$\lambda\in S_j$ in this event. Since $\lambda\ne0$, for any
$d\ne d'$ we have two nonzero integers whose ratio gives
\[
     a=\frac{a^{-1}\lambda(d-d')}{a^{-2}\lambda(d-d')}\in\Q .
\]
The first position also gives $D-D\subset |a/\lambda|\Z$.
Taking any $d_0\in D$ proves the assertion.
\end{proof}

\subsection{Reduction to integer digits}
By Corollary~\ref{commensurate}, we may choose $c>0$ so that
$D_0=(D-d_0)/c\subset\Z$ and $\gcd(D_0-D_0)=1$. To do this,
multiply the scale given by the corollary by the greatest common
divisor of the resulting integer differences. With this choice
of $c$, the affine map $L$ defined in \eqref{affine-map}
conjugates the original IFS to the one with expansion $a$ and
digit set $D_0$.
The pushforward $L_*\mu$ has spectrum $c\Lambda$, since composing
its exponentials with $L$ changes the original basis functions
only by constant factors of modulus one. The OSC is preserved by
this conjugacy.

For the rest of the proof write $D,\mu,\Lambda$ for
$D_0,L_*\mu,c\Lambda$, respectively. In particular,
\[
     0\in D\subset\Z,\qquad \gcd(D-D)=1,\qquad 0\in\Lambda .
\]
All objects from Section~\ref{sec:agreement}, in particular
$\mathbb P$, $H_j$, $M_D$, $S_j$ and the probabilities
$\mathbb P_j$ in \eqref{spectral-law}, now refer to the
normalized IFS.

\begin{remark}
Lu's theorem gives a short proof of integrality after this
normalization. For $a>1$ apply \cite[Theorem~1.1]{Lu} directly.
For $a<-1$, write $a=-P/Q$ with $P,Q$ positive integers.
Grouping digits in pairs gives
\[
 Q\Pi(\omega)=\sum_{k=1}^\infty
     (a^2)^{-k}\big(-P\omega_{2k-1}+Q\omega_{2k}\big).
\]
The $m^2$ integers $-Pd+Qd'$, $(d,d')\in D^2$, are pairwise
distinct. Indeed, since $a=-P/Q$, we have
\[
 (\phi_d\circ\phi_{d'})(x)
   =a^{-2}\left(x+\frac{-Pd+Qd'}{Q}\right).
\]
Thus two pairs yielding the same integer would define the same
map and hence would coincide by Section~\ref{sec:decoding}.
Each new digit has weight $1/m^2$, and dilation by $Q$ preserves
spectrality. Lu's theorem gives $a^2\in\N$, so $a\in\Z$ by rationality.
\end{remark}

We give a direct argument as well. We adapt the finite-prefix
method of Lu \cite[Section~4.2]{Lu} to a single lattice carrying
asymptotically all of $\mathbb P_j$. This avoids a decomposition
of the whole spectrum. We first prove the logarithmic Fourier
decay estimate of Gao and Ma \cite{GM} in the form needed for
either sign of $a$.

\begin{lemma}\label{decaylemma}
Suppose $|a|=P/Q$ in lowest terms, with $P>Q\ge2$. Then for the
equal-weight measure $\mu$ there are constants $C,\beta>0$ such that
\begin{equation}\label{logdecay}
 |\widehat\mu(\xi)|\le C\big(\log(2+|\xi|)\big)^{-\beta}
                                      \qquad(\xi\in\R).
\end{equation}
\end{lemma}
\begin{proof}
Fix $u\in D-D$ with $u\ne0$ and set $b=P/Q$. For large $|\xi|$,
put $z_i=|u\xi|b^{-i}$ and let $n$ be the last index with $z_n\ge1$.
Choose $0<\varepsilon<1/(P+Q)$. Call an index $1\le i\le n$
good if $\operatorname{dist}(z_i,\Z)<\varepsilon$, and bad otherwise.
At a bad index the two digits with difference $u$ force a definite
loss in the modulus of the mask. Indeed,
\[
 \begin{aligned}
 |M_D(a^{-i}\xi)|^2
    &=1-\frac{2}{m^2}\sum_{\substack{d,d'\in D\\d<d'}}
           \big(1-\cos(2\pi a^{-i}\xi(d-d'))\big)\\
    &\le 1-\frac{2}{m^2}\big(1-\cos(2\pi\varepsilon)\big)
        =:\eta^2<1 .
 \end{aligned}
\]
It remains to count the bad indices.

At a good index let $k_i$ be the integer nearest to $z_i$.
If $i,i+1$ are good, then $Pz_{i+1}=Qz_i$ gives
$|Pk_{i+1}-Qk_i|<(P+Q)\varepsilon<1$. Hence $Pk_{i+1}=Qk_i$.
Along a run of $r$ good indices ending at $i$ we obtain
$P^{r-1}k_i=Q^{r-1}k_{i-r+1}$. Coprimality and $1\le z_n<b$ give
$
       Q^{r-1}\mid k_i$ and $ 1\le k_i\le 2b^{n-i+1}.$
Since $Q\ge2$, this bounds the run length by $C_1(n-i+1)$.

Read the indices backwards from $n$. After $\ell$ indices have
been read, the next run of good indices has length at most
$C_1(\ell+1)$, possibly zero. Reading this run and the next bad
index, if present, multiplies $\ell+1$ by at most $C_1+2$. If there are $N$ bad indices, at most $N+1$ such steps
are needed. Thus $n+1\le(C_1+2)^{N+1}$, so $N\ge c_1\log(n+1)-1$.
The Fourier product now gives
$|\widehat\mu(\xi)|\le\eta^N\le C_2(n+1)^{-\beta}$ for some
$\beta>0$. Since $n=\lfloor\log_b|u\xi|\rfloor$, this proves
\eqref{logdecay} after adjusting the constant for bounded $\xi$.
\end{proof}

\subsection{Excluding a rational noninteger}
For a reduced fraction $|a|=P/Q$ with $Q>1$, we will show that
the lattice on which $\mathbb P_j$ concentrates must have vanishing
$\mathbb P_j$-mass.

\begin{proposition}\label{integer}
Under the hypotheses of Theorem~\ref{main}, $a$ is an integer.
\end{proposition}
\begin{proof}
Suppose $|a|=P/Q$ in lowest terms with $P>Q\ge2$.
Put $\Lambda_0=\Lambda\cap Q^{-1}\Z$. Proposition~\ref{exact}
with $J=\{1\}$ gives
\begin{equation}\label{lattice-concentration}
                  \mathbb P_j(\Lambda_0)\longrightarrow1 .
\end{equation}
Recall that B\'ezout's identity expresses the greatest common divisor
of finitely many integers as an integer linear combination of those
integers. Since $\gcd(D-D)=1$, there are integers $k_u$, $u\in D-D$,
such that $\sum_{u\in D-D}k_u u=1$. If
$a^{-1}\lambda(D-D)\subset\Z$, then
\[
  a^{-1}\lambda=\sum_{u\in D-D}k_u(a^{-1}\lambda u)\in\Z.
\]
Thus $\lambda\in a\Z\subset Q^{-1}\Z$.

We first bound the positions at which two frequencies in
$\Lambda_0$ can be orthogonal. Since $D\subset\Z$, the mask
$M_D(\xi)$ is a nonzero Laurent polynomial in $e^{-2\pi\mathrm i\xi}$.
It has finitely many zeros modulo one. Choose a common denominator
$q\ge1$ for the rational ones, taking $q=1$ if there are none.
If $\delta=\lambda-\lambda'$ for distinct $\lambda,\lambda'\in\Lambda_0$
and $M_D(a^{-s}\delta)=0$, then $a^{-s}\delta$ is rational and
$q a^{-s}\delta$ is a nonzero integer. Since $Q\delta\in\Z$ and $\gcd(P,Q)=1$,
$
       \frac{q Q^{s-1}(Q\delta)}{P^s}\in\Z$ and hence 
$ P^s\mid qQ\delta.$
In particular,
\begin{equation}\label{height}
        |\delta|\ge \frac{P^s}{qQ}.
\end{equation}
Taking $\lambda'=0$ in \eqref{height} and using \eqref{only}
gives $|\lambda|\ge P^j/(qQ)$ for $\lambda\in S_j\cap\Lambda_0$.

We now show that $\mathbb P_j(\Lambda_0)\le Cj^{-2\beta}$ for
all sufficiently large $j$, where $\beta$ is as in
Lemma~\ref{decaylemma}. We need a frequency scale that grows faster
than $|a|^n$ for Fourier decay, yet slowly enough for orthogonality
to be detected in the first $n$ digits. Since $|a|=P/Q<P$, choose
$|a|<b<P, \tau>1$ and $ b^\tau<P.$
Fix a large $j$ and set $n_0=j$, $n_{k+1}=\lceil\tau n_k\rceil$.
Since $P^j/(qQ)>b^j$ for large $j$, the sets
\[
 A_k=\{\lambda\in S_j\cap\Lambda_0:
                 b^{n_k}\le|\lambda|<b^{n_{k+1}}\},\qquad k\ge0,
\]
partition $S_j\cap\Lambda_0$. For distinct $\lambda,\lambda'\in A_k$,
\[
 |\lambda-\lambda'|<2b^{n_{k+1}}\le 2b(b^\tau)^{n_k}
                          <\frac{P^{n_k}}{qQ}.
\]
The last inequality holds uniformly in $k$ since $b^\tau/P<1$ and
$n_k\ge j$.
By \eqref{product} at least one mask factor vanishes, and
\eqref{height} places every such zero within the first $n_k$ digits.
Thus the functions
\[
 E_{\lambda,n_k}(\omega)=
  \exp\!\left(2\pi\mathrm i\lambda
          \sum_{s=1}^{n_k}a^{-s}\omega_s\right),\qquad \lambda\in A_k,
\]
are orthonormal in $\mathcal H$.

Since $j\le n_k$, the function $H_j$ depends only on this prefix.
The remaining sum in $\Pi$ is independent of the prefix and has the
law of $a^{-n_k}\Pi$. Consequently
\[
 |\langle H_j,E_\lambda\rangle|^2
    =|\langle H_j,E_{\lambda,n_k}\rangle|^2
         |\widehat\mu(a^{-n_k}\lambda)|^2 .
\]
For $\lambda\in A_k$ we have
$\log |a^{-n_k}\lambda|\ge n_k\log(b/|a|)$, with $\log(b/|a|)>0$.
By \eqref{logdecay}, Bessel's inequality and $\|H_j\|_2=1$,
\[
 \mathbb P_j(A_k)
 \le C n_k^{-2\beta}\sum_{\lambda\in A_k}
           |\langle H_j,E_{\lambda,n_k}\rangle|^2
 \le C n_k^{-2\beta},
\]
where $C$ is independent of $j$ and $k$. Since $n_k\ge j\tau^k$,
\[
 \mathbb P_j(\Lambda_0)=\sum_{k\ge0}\mathbb P_j(A_k)
      \le C j^{-2\beta}\sum_{k\ge0}\tau^{-2\beta k}
      \longrightarrow0 .
\]
This contradicts \eqref{lattice-concentration}.
\end{proof}

\begin{proof}[Proof of Theorem~\ref{main}]
Deng and Chen \cite[Theorem~1.1]{DC} give equality of the weights.
Returning to the original digit set, Corollary~\ref{commensurate}
and Proposition~\ref{integer} give $D-D\subset c\Z$ and $a\in\Z$.
For distinct $I=(d_1,\ldots,d_n)$ and $J=(d'_1,\ldots,d'_n)$ in $D^n$,
almost sure decoding in Section~\ref{sec:agreement} gives
$\alpha_I\ne\alpha_J$. Since
\[
         \alpha_I-\alpha_J=\sum_{s=1}^n a^{n-s}(d_s-d'_s)\in c\Z ,
\]
we have $\Delta_n\ge c$ for all $n$. The OSC follows from
\cite[Proposition~3.1]{DC}.
\end{proof}

\end{document}